\documentclass[11pt,a4paper]{article}
\usepackage{geometry}
\usepackage{CJKutf8}
\usepackage{amsmath,amssymb,amsthm}
\usepackage{mathrsfs}
\usepackage[T1]{fontenc}
\usepackage{amsfonts}
\usepackage{dsfont}
\usepackage{amscd}
\usepackage[dvips]{graphicx}
\usepackage{color, xcolor}
\usepackage{latexsym}  
\usepackage{indentfirst} 
\usepackage{hyperref}     
\usepackage{enumitem}
\usepackage{xypic}

\theoremstyle{definition}

\newtheorem{thm}{Theorem}[section]
\newtheorem{lem}[thm]{Lemma}
\newtheorem{cor}[thm]{Corollary}

\newtheorem{prop}[thm]{Proposition}

\newtheorem{rk}{Remark}[section]

\newcommand{\nc}[2]{\newcommand{#1}{#2}}

\nc{\CC}{\mathbb{C}}

\DeclareMathOperator{\e}{\bf e}
\DeclareMathOperator{\h}{\mathds{h}_q}
\DeclareMathOperator{\m}{\overline{\mathds{h}}_q}

\newcommand{\kf}{\mathds{k}}

\def\otm{\otimes}
\def\dim{{\rm\,dim}}

\def\lr#1{\left\langle\,#1\,\right\rangle}

\newcommand{\affil}[2][1]{\textsuperscript{#1}#2}

\newcommand{\cm}[1]
{\left(\begin{matrix}
#1
\end{matrix}
\right)
}

\newcommand{\cb}[1]
{\left(#1
\right)
}

\newenvironment{pf}{\noindent{\bf Proof}.}{\hfill $ \square $ \vskip 4mm}

\allowdisplaybreaks[4]
\numberwithin{equation}{section}
\date{}
\begin{document}
\thispagestyle{empty}

\begin{center}
{\bf{\LARGE\raggedright Hopf Algebra Structures  on Localizations of Bialgebras by Manin's  Method}}
\footnotetext {
$\dag$ Corresponding author: slyang@bjut.edu.cn}


\bigbreak

\normalsize Yujie Gao$^1$,  Shilin Yang$^{{2}^{\dag}}$

{\normalsize  \affil[1]{\text{‌School of Mathematics and Statistics‌},  
          \text{Weifang University, Weifang}, \\
         \text{Shandong}, 
          \text{261061}, 
          \text{P. R. China}}}
          
 {\normalsize   \affil[2]{\text{School of Mathematics, Statistics and Mechanics},
 \text{Beijing University of Technology},\\
   \text{Beijing},  \text{100124}, \text{P. R. China}}}\\
   
\end{center}

\begin{quote}
{\noindent{\bf Abstract.}
In this paper, we establish a family of Hopf algebras $H_q$   by localizations of bialgebras from Manin's  constructing method associated with a quadratic algebra.  The  group consisting of group-like elements of $H_q$ are determined. For an $n$-th ($n>2$) primitive  root of unity $q$, we  establish a finite-dimensional Hopf quotient $\m$. Finally, we determine the Ext-quiver of $\m$ and show that it is a direct sum of $N$ copies of a special biserial algebra, hence of tame representation type.


}

\end{quote}

\section*{Introduction}

Given a quadratic algebra, one can get a universal matrix bialgebra
by the   Manin's approach,  whose defining relations determined by those of  quadratic algebra and its quadratic dual \cite{M}. Fundamental examples include the
quantum plane  as well as  general quadratic coordinate algebras
\cite{Sudbery}. More recently, Silantyev extended the
theory of Manin matrices to arbitrary quadratic algebras
and investigated their categorical and representation-
theoretic properties \cite{Silantyev2021,Silantyev2022}.
 Jing,
Liu and Zhang \cite{JingLiuZhang2024} investigated  multiparameter
Manin matrices and their quantum determinants, as well as  twisting and quantum-symmetric
equivalences for universal quantum groups associated
with graded algebras \cite{HuangEtAl2024,HuangEtAl2025}.
These results provide a framework for studying quantum
endomorphisms of quadratic algebras.

For a matrix bialgebra, obtaining a Hopf algebra often
requires adjoining inverses of suitable elements,
typically related to quantum determinants. 
Nevertheless,  every bialgebra arising from Manin's
construction
does not automatically provide an explicit Hopf algebra
structure. This raises the problem of
finding appropriate elements for localization and
determining whether the resulting algebra admits
an antipode. Once such a Hopf algebra has been
constructed, it is  natural to determine its
group-like elements and investigate the quotients
 when the parameter is a root of unity. 
%
Motivated by the above questions, as an example, we consider the
quadratic algebra
\[
A_q=\kf\langle x,y\rangle/(x^2,yx-qxy),
\qquad q\in\kf^\times,
\]
and thus get the associated Manin matrix bialgebra
$\e(A_q)$. Then we localize $\e(A_q)$ to $H_q$ and prove
that  
 $H_q$ admits a Hopf
algebra structure
and obtain its PBW basis. To construct a Hopf quotient  of $H_q,$
 a first step is to determine
   Berezinian-type group-like elements, which form a group isomorphic to $\mathbb Z^2$ if $q$  is of finite order greater than two, and to $\mathbb Z$ otherwise.
 For a primitive
$n$-th root of unity $q$ with $n>2$,
we get a Hopf quotient $\m$ of
dimension $4N^2$, where
$N=\operatorname{lcm}(2,n)$.
 Finally, we determine  Ext-quiver of $\m$ and prove
that, as an algebra, it is a direct sum
of $N$ copies of a special biserial
algebra. In particular, $\m$ is of
tame representation type. It is remarked that 
recent works on finite-dimensional Hopf
algebras of tame representation type have been explored
\cite{LinYang2024,GuoYang2025}. In this setting,
the Ext-quiver and the defining relations of Hopf algebra provide
an identifying the underlying algebra,
 whose
indecomposable modules have been studied 
systematically by means in \cite{WaldWasch,ButlerRingel,Ringel2023}.

The paper is organized as follows.
Section~\ref{sec-1} introduces the matrix bialgebra
and studies its Ore localizations.
Section~\ref{sec-2} establishes the Hopf algebra
structure of $H_q$. Section~\ref{sec-3} determines
the group-like elements of $H_q$.
Section~\ref{sec-4} investigates its Hopf quotients
and the representation-theoretic structure
of the finite-dimensional quotient $\m$.

Throughout this paper, let $\kf$ be an
algebraically closed field of characteristic
zero, and let $q\in\kf^\times$.
We use the following notations,
\[
\begin{array}{rcl}
\mathbb Z
&:& \text{the set of integers},\\[2mm]
\mathbb Z_n
&:& \text{the residue ring of }\mathbb Z\text{ modulo }n,\\[2mm]
\operatorname{G}(H)
&:& \text{the group of group-like elements of a Hopf algebra }H,\\[2mm]
\operatorname{rad}(A)
&:& \text{the Jacobson radical of an algebra }A,\\[2mm]
\operatorname{lcm}(m,n)
&:& \text{the least common multiple of }m\text{ and }n.
\end{array}
\]

\section{The matrix bialgebra and its Ore localizations}
\label{sec-1}

 In this section, we give
an explicit presentation of the bialgebra constructed from quantum plane $A^{1|1}$. Then we consider its
localizations to get a Hopf algebra.

\subsection{The matrix bialgebra associated with $A_q$}

 Consider the quadratic algebra
\[
A_q=\kf\lr{x,y}/\cb{x^2,yx-qxy}.
\]
Its quadratic dual is given by
\[
A_q^!=\kf\lr{\xi,\eta}/
\cb{\eta^2,\xi\eta+q\eta\xi}.
\]
Following Manin's construction
(see \cite[Theorem~7.3]{Man}), we get
the associated matrix bialgebra $\e(A_q)$,
generated by the entries of the matrix
\[
A=\cm{a&b\\c&d},
\]
subject to the following relations:

\[
\begin{aligned}
&ab=-qba, \  ac=-qca,\\
&db=qbd,\ dc=qcd, \\ 
&bc=cb,\ b^2=c^2=0, \\
&da-ad=(q-q^{-1})bc.
\end{aligned}
\]
Comultiplications are defined on the generators by
\[
\begin{aligned}
\Delta(a)&=a\otimes a+b\otimes c, \ \Delta(b)=a\otimes b+b\otimes d,\\
\Delta(c)&=c\otimes a+d\otimes c, \ \Delta(d)=c\otimes b+d\otimes d,
\end{aligned}
\]
and
\[
\varepsilon(a)=\varepsilon(d)=1,\quad 
\varepsilon(b)=\varepsilon(c)=0.
\]

The algebra $\e(A_q)$ has a $\kf$-basis
\begin{equation}\label{lem:pbw-e}
\left\{
a^i d^j b^\epsilon c^\delta
\mid i,j\geq 0,\ 
\epsilon,\delta\in\{0,1\}
\right\}.
\end{equation}

Indeed, let $R_0=\kf[b,c]/(b^2,c^2)$ and
$R_1=R_0[a;\sigma]$, where
$\sigma(b)=-qb$ and $\sigma(c)=-qc$.
Define an automorphism $\tau$ of $R_1$
and a $\tau$-derivation $\delta$ by
\[
\begin{gathered}
\tau(a)=a,\quad
\tau(b)=qb,\quad
\tau(c)=qc,\\
\delta(a)=(q-q^{-1})bc,\quad
\delta(b)=\delta(c)=0.
\end{gathered}
\]
These maps are compatible with the defining
relations, so that
\[
\e(A_q)\cong R_1[d;\tau,\delta].
\]
The standard basis theorem for Ore
extensions gives the desired basis.

\begin{rk} Applying Manin construction, we require $q^2\ne -1$ to get the 
bialgebra $\e(A_q)$. However, here $\e(A_q)$ is still well-defined when $q^2=-1$. 
Also, $\e(A_q)$ is not quantum \(GL(1|1)\). 
 For,  the standard quantum \(GL_q(1|1)\) usually has the following different relations:
   \[
   ab=qba,\quad ac=qca,\quad db=q^{-1}bd,\quad dc=q^{-1}cd,
   \qquad
   bc=-cb,\qquad b^2=c^2=0.
   \]
\end{rk}

\subsection{Ore conditions}

We now consider localizations of $\e(A_q)$ that will
be used in the construction of $H_q$. 

For an element $s$ of an algebra $R$, we write
\[
R[s^{-1}]
=
R\lr{t}/\cb{st-1,ts-1}
\]
for the algebra obtained by adjoining a two-sided
inverse of $s$.

\subsubsection{The first localization}

We first consider the element
\[
g=ad-q^{-1}bc.
\]
By (\ref{lem:pbw-e}), multiplication
by $ad$ on either side is injective in
the associated graded algebra with respect
to the filtration by total degree in
$a$ and $d$. Since the leading term of
$g=ad-q^{-1}bc$ is $ad$, it follows that
$g$ is regular in $\e(A_q)$.

The defining relations of $\e(A_q)$ yield
\begin{equation*}\label{eqn1-1}
ga-ag=(q-q^{-3})abc
\end{equation*}
and
\[
g(abc)=q^4(abc)g.
\]
It follows that
\[
\begin{aligned}
g^2a
 &=g\bigl(ag+(q-q^{-3})abc\bigr)  
 =ag^2+(q-q^{-3})(1+q^4)abc\,g.
\end{aligned}
\]

Furthermore, using
\[
ba=-q^{-1}ab,\qquad ca=-q^{-1}ac,\qquad
bd=q^{-1}db,\qquad cd=q^{-1}dc
\]
and
\[
da=ad+(q-q^{-1})bc,
\]
we obtain
\[
\begin{aligned}
gb
  &=(ad-q^{-1}bc)b
   =adb
   =qabd,\\
bg
  &=b(ad-q^{-1}bc)
   =bad
   =-q^{-1}abd.
\end{aligned}
\]
Hence
\[
gb=-q^2bg.
\]
Similarly,
\[
\begin{aligned}
gc
  &=(ad-q^{-1}bc)c
   =adc
   =qacd
   =-q^2cad,\\
cg
  &=c(ad-q^{-1}bc)
   =cad,
\end{aligned}
\]
and therefore
\[
gc=-q^2cg.
\]

Finally,
\[
gd=ad^2-q^{-1}bcd,
\]
and
\[
\begin{aligned}
dg
 =dad-q^{-1}dbc
 =(ad+(q-q^{-1})bc)d-q^{-1}dbc
 =ad^2-q^{-1}bcd,
\end{aligned}
\]
where we have used $dbc=q^2bcd$. Thus $gd=dg$.

Consequently, we have
\begin{equation}\label{eqn1-2}
\begin{aligned}
&g^2a=ag^2+(q-q^{-3})(1+q^4)abc\,g,\\
&gb=-q^2bg,\qquad
gc=-q^2cg,\qquad
gd=dg.
\end{aligned}
\end{equation}

Let
\[
S_g=\left\{g^n\mid g=ad-q^{-1}bc,\ n\ge0\right\}.
\]
For every $n\geq1$, \eqref{eqn1-2} gives
\[
g^n b=(-q^2)^n bg^n,\qquad
g^n c=(-q^2)^n cg^n,\qquad
g^n d=dg^n,
\]
and
\[
bg^n=(-q^{-2})^n g^n b,\qquad
cg^n=(-q^{-2})^n g^n c,\qquad
dg^n=g^n d.
\]
Moreover,
\[
g^2a=
\bigl(ag+(q-q^{-3})(1+q^4)abc\bigr)g,
\]
and hence, for every $n\geq1$,
\[
g^{n+1}a=r_n g^n
\]
for some $r_n\in\e(A_q)$. Likewise, one has
\[
ag^{n+1}=g^n r'_n
\]
for some $r'_n\in\e(A_q)$.

\begin{prop}
The multiplicative set $S_g=\left\{g^n\mid g=ad-q^{-1}bc,\ n\ge0\right\}$ is a left (resp. right) Ore set in $\e(A_q)$. Equivalently, there exists an Ore localization $H_q^1:=\e(A_q)[g^{-1}].$ 
\end{prop}

\begin{proof}
The preceding identities imply that, for every
$s\in S_g$ and $x\in\{a,b,c,d\}$, there exist
$s_1,s_2\in S_g$ and $x_1,x_2\in\e(A_q)$ such that
\[
s_1x=x_1s,\qquad xs_2=sx_2.
\]
Since $a,b,c,d$ generate $\e(A_q)$, both Ore
conditions hold for all elements of $\e(A_q)$.

Moreover, $g$ is regular, so every element
of $S_g$ is regular. Hence $S_g$ is a
two-sided denominator set, and the Ore
localization
\[
H_q^1=\e(A_q)[g^{-1}]
\]
exists.
\end{proof}

Similarly, if we consider the element
\[
h=ad+qbc.
\]
By the  analogous way, we obtain the following result.

\begin{prop}
The multiplicative set
$S_h=\{h^n\mid h=ad+qbc,\ n\geq0\}$
is a left (resp. right) Ore set in $\e(A_q)$.
Equivalently, there exists an Ore localization
$H_q^2:=\e(A_q)[h^{-1}]$.
\end{prop}

Although the two localizations are defined by inverting
different elements, they are canonically isomorphic.
 To see this, set
\[
C=q+q^{-1}.
\]
Since $(bc)^2=0$, the defining relations give
\[
adbc=q^2abcd,
\qquad
bcad=q^{-2}abcd,
\]
so
\[
adbc=q^4bcad.
\]
Hence
\[
gbc
=(ad-q^{-1}bc)bc
=adbc
=q^4bcad
=q^4bcg,
\]
and similarly,
\[
hbc=q^4bch.
\]

Now in
$H_q^1=\e(A_q)[g^{-1}]$, $g$ is invertible.
Set $y=g^{-1}bc$.
The relation $gbc=q^4bcg$ implies $
bcg^{-1}=q^4g^{-1}bc,$
and therefore
\[
y^2
=g^{-1}bc\,g^{-1}bc
=q^4g^{-2}(bc)^2
=0.
\]
Since
\[
h=ad+qbc=g+(q+q^{-1})bc
=g+Cbc
=g\bigl(1+Cg^{-1}bc\bigr)
=g(1+Cy)
\]
and $y^2=0$, the element $1+Cy$ is invertible, with inverse
$1-Cy$. Hence $h$ is invertible in $H_q^1$.

The converse  is similar to see  the element $g$ is invertible in
$H_q^2$.

By the universal property of Ore localization, the identity map on
$\e(A_q)$ extends uniquely to algebra homomorphisms
\[
\Phi:H_q^1\longrightarrow H_q^2,
\qquad
\Psi:H_q^2\longrightarrow H_q^1.
\]
These homomorphisms are mutually inverse. Hence $
H_q^1\cong H_q^2$
canonically as algebras. Under this canonical identification, both
localizations may be regarded as
\[
\e(A_q)[g^{-1},h^{-1}].
\]

%
%
%
%

\subsubsection{The second localization}

Let
\[
S_{a,d}=\{a,d \,|\, \langle a,d\rangle\}
\]
be the multiplicative set generated by $a$ and $d$.
By (\ref{lem:pbw-e}), the algebra \(\e(A_q)\) has a PBW basis of ordered monomials
\[
\{a^i d^j b^\epsilon c^\delta
\mid i,j\geq 0,\ \epsilon,\delta\in\{0,1\}\}.
\]
Multiplication by $a$ or $d$ on either
side sends distinct basis monomials to
nonzero scalar multiples of distinct
basis monomials. Hence $a$ and $d$ are
regular in $\e(A_q)$, and so is every
element of $S_{a,d}$.

We first verify the right Ore relations for the generators. For $a$, one has
\[
\begin{aligned}
&aa=aa,\quad
ba=a(-q^{-1}b),\quad
ca=a(-q^{-1}c),\\
&da^2=
a\Bigl(ad+(q-q^{-1})(1+q^2)q^{-2}bc\Bigr).
\end{aligned}
\]
For $d$, one has
\[
\begin{aligned}
&dd=dd,\quad
bd=d(q^{-1}b),\quad
cd=d(q^{-1}c),\\
&ad^2=
d\Bigl(da-(q-q^{-1})(1+q^2)q^{-2}bc\Bigr).
\end{aligned}
\]
Hence the required right Ore relations hold for each generator with
respect to $a$ and $d$.
 By induction on the length of a word in the generators, for every \(r\in\e(A_q)\) and every \(s\in S_{a, d}\) there exist \(s'\in S_{a, d}\) and \(r'\in\e(A_q)\) such that
\[
r s' = s r'.
\]
Thus \(S_{a, d}\) is a right Ore set. The left Ore condition follows by analogous computations. Hence \(S_{a, d}\) is a two-sided Ore set.

Since every element of $S_{a,d}$ is regular, $S_{a,d}$ is a two-sided
 Ore set. Therefore, the Ore localization
can be written as
\[
H_q=\e(A_q)[a^{-1},d^{-1}].
\]

\subsubsection{Relations between two localizations}
\label{subsec-1}


Now we  show that
\[
H_q=\e(A_q)[a^{-1},d^{-1}]
\qquad\text{and}\qquad
H_q^1=\e(A_q)[g^{-1}]
\]
are also canonically isomorphic.

Indeed, let $x=bc$. Then $x^2=0$, and the defining relations give
\[
ax=q^2xa,\qquad dx=q^2xd.
\]
Hence
\[
ad\,x=q^4x\,ad.
\]
Since $ad$ is invertible in $\e(A_q)[a^{-1},d^{-1}]$, it follows that
\[
x(ad)^{-1}=q^4(ad)^{-1}x,
\]
and therefore
\[
\bigl((ad)^{-1}x\bigr)^2=0.
\]
Now
\[
g
=ad-q^{-1}x
=ad\bigl(1-q^{-1}(ad)^{-1}x\bigr).
\]
Thus $g$ is invertible in $\e(A_q)[a^{-1},d^{-1}]$, with inverse
\[
\begin{aligned}
g^{-1}
&=\bigl(1+q^{-1}(ad)^{-1}x\bigr)(ad)^{-1}
=d^{-1}a^{-1}
  +q^{-1}d^{-1}a^{-1}bc\,d^{-1}a^{-1}.
\end{aligned}
\]
Thus  $g^{-1}\in \e(A_q)[a^{-1},d^{-1}]$.

Conversely,  we consider $\e(A_q)[g^{-1}]$.
Since
\[
xa=q^{-2}ax,\qquad xd=q^{-2}dx,
\]
we have
\[
x\,ad=q^{-4}ad\,x.
\]
Hence
\[
xg
=x(ad-q^{-1}x)
=xad
=q^{-4}ad\,x
=q^{-4}gx,
\]
where we have used $x^2=0$. It follows that
\[
g^{-1}x=q^{-4}xg^{-1},
\]
so $
(g^{-1}x)^2=0.$
Since $g^{-1}x$ is nilpotent, the element
$1+q^{-1}g^{-1}x$ is invertible. Hence $ad
=g+q^{-1}x
=g\bigl(1+q^{-1}g^{-1}x\bigr)$ is invertible in
$\e(A_q)[g^{-1}]$.

Moreover,
\[
da
=ad+(q-q^{-1})x
=ad\bigl(1+(q-q^{-1})(ad)^{-1}x\bigr).
\]
Since $ad\,x=q^4x\,ad$, we have
\[
\bigl((ad)^{-1}x\bigr)^2=0.
\]
Thus $da$ is also invertible in $\e(A_q)[g^{-1}]$.

The invertibility of both $ad$ and $da$ implies that $a$ and $d$ are
invertible. Indeed, the invertibility of $ad$ provides a right inverse
for $a$ and a left inverse for $d$, whereas the invertibility of $da$
provides a left inverse for $a$ and a right inverse for $d$. 

Since $g$ is invertible in $H_q$ and $a,d$ are invertible in $H_q^1$,
the universal properties of the corresponding Ore localizations yield
algebra homomorphisms
\[
H_q\longrightarrow H_q^1,
\qquad
H_q^1\longrightarrow H_q,
\]
both extending the identity map on $\e(A_q)$. By uniqueness in the
universal property, these homomorphisms are mutually inverse. Therefore
\[
H_q\cong H_q^1
\]
canonically as algebras.

%
%
%
%

Consequently,
\[
H_q\cong H_q^1\cong H_q^2
\]
canonically as algebras.

In what follows, we identify these canonically
isomorphic localizations and write $H_q$ for
the resulting algebra.

\section{Hopf algebras $H_q$}\label{sec-2}

The algebra $H_q$  can be viewed as the algebra  generated by $
a,\ b,\ c,\ d,\ a^{-1},\ d^{-1}$
subject to
\[
\begin{aligned}
&ab=-qba, \  ac=-qca,\\
&db=qbd,\ dc=qcd, \\ 
&bc=cb,\ b^2=c^2=0, \\
&da-ad=(q-q^{-1})bc,\\
&aa^{-1}=a^{-1}a=1=dd^{-1}=d^{-1}d.
\end{aligned}
\]
 By the above discussion, the elements $g$ and $h$ are invertible in $H_q$. Moreover,
\begin{align}
&bg^{-1}=-q^2g^{-1}b,\qquad
cg^{-1}=-q^2g^{-1}c,\qquad
g^{-1}d=dg^{-1},
\label{eqn2-1}\\
&ah^{-1}=h^{-1}a,\qquad
bh^{-1}=-q^2h^{-1}b,\qquad
ch^{-1}=-q^2h^{-1}c.
\label{eqn2-2}
\end{align}

\begin{thm}\label{thm2-1}
$H_q$ is a Hopf algebra with a basis 
\[
\mathcal B_H=
\left\{\, a^m\, b^\varepsilon\, c^\delta\, d^n
\;\middle|\;
m,n\in\mathbb Z,\ \varepsilon,\delta\in\left\{0,1\right\}
\,\right\}.
\]
\end{thm}

\begin{pf}
The key point is that in \(H_q\), both \(a\) and \(d\) are invertible, while \(b,c\) are nilpotent. Hence the matrix
\[
A=\cm{a&b\\c&d}
\]
becomes invertible in \(M_2(H_q)\). 

Since \(d\) is invertible in \(H_q\), the Schur complement with respect to \(d\) is
\[
X=\bigl(a-bd^{-1}c\bigr)^{-1}=g^{-1}d.
\]
This inverse exists because, if \(N=bd^{-1}c\), then \(N^2=0\), so
\[
a-bd^{-1}c=a(1-a^{-1}N)
\]
is invertible. Indeed,
\[
bd^{-1}c\,bd^{-1}c
=bd^{-1}(bc)d^{-1}c
=bd^{-1}b\,c d^{-1}c=0,
\]
using \(bd^{-1}b=0\).

Thus
\[
A^{-1}
=
\begin{pmatrix}
X & -Xbd^{-1}\\[2mm]
-d^{-1}cX & d^{-1}+d^{-1}cXbd^{-1}
\end{pmatrix}=\cm{g^{-1}d&-qg^{-1}b\\-q^{-1}\,c\,g^{-1}&h^{-1}a}.
\]
Here, \[h^{-1}a=d^{-1}+d^{-1}cXbd^{-1}\]
by defining relations.
On the generators, we define
\[
\Delta(A)=A\otimes A,
\]
i.e.
\[
\Delta(a)=a\otimes a+b\otimes c,\qquad
\Delta(b)=a\otimes b+b\otimes d,
\]
\[
\Delta(c)=c\otimes a+d\otimes c,\qquad
\Delta(d)=c\otimes b+d\otimes d.
\]
We must check that \(\Delta(a)\) and \(\Delta(d)\) are invertible in \(H_q\otimes H_q\). Now
\[
\Delta(a)=a\otimes a+b\otimes c
=(a\otimes a)\bigl(1+(a^{-1}b)\otimes(a^{-1}c)\bigr).
\]
Let
\[
N_a=(a^{-1}b)\otimes(a^{-1}c).
\]
Since \((a^{-1}b)^2=0\) and \((a^{-1}c)^2=0\), we have \(N_a^2=0\). Hence
\[
\Delta(a)^{-1}
=(1-N_a)(a^{-1}\otimes a^{-1}).
\]
Similarly,
\[
\Delta(d)=d\otimes d+c\otimes b
=(d\otimes d)\bigl(1+(d^{-1}c)\otimes(d^{-1}b)\bigr),
\]
and
\[
N_d=(d^{-1}c)\otimes(d^{-1}b)
\]
also satisfies \(N_d^2=0\). Therefore
\[
\Delta(d)^{-1}
=(1-N_d)(d^{-1}\otimes d^{-1}).
\]
So \(\Delta\) extends uniquely to \(H_q\to H_q\otimes H_q\) by
\[
\Delta(a^{-1})=\Delta(a)^{-1}=a^{-1}\otimes a^{-1}
-q^{2}\,a^{-2}b\otimes a^{-2}c,\]
and 
\[
\Delta(d^{-1})=\Delta(d)^{-1}=
d^{-1}\otimes d^{-1}
-
q^{-2}\,c\,d^{-2}\otimes b\,d^{-2},
\]
where  \(a^{-2}=(a^{-1})^2, \quad d^{-2}=(d^{-1})^2\).

Coassociativity follows from
\[
(\Delta\otimes\mathrm{id})\Delta(A)
=
A\otimes A\otimes A
=
(\mathrm{id}\otimes\Delta)\Delta(A).
\]
Since both sides are algebra homomorphisms, this identity extends to
all of $H_q$.

The counit on $\e(A_q)$ is given by
\[
\varepsilon(a)=\varepsilon(d)=1,
\qquad
\varepsilon(b)=\varepsilon(c)=0.
\]
Since
\[
\varepsilon(a)=\varepsilon(d)=1,
\]
the counit extends uniquely to $H_q$ by
\[
\varepsilon(a^{-1})
=
\varepsilon(d^{-1})
=
1.
\]
Moreover,
\[
(\varepsilon\otimes\mathrm{id})\Delta(A)=A,
\qquad
(\mathrm{id}\otimes\varepsilon)\Delta(A)=A.
\]
Hence the counit identities hold on $H_q$, and therefore $H_q$ is a
bialgebra.

Define \(S\) on the matrix generators by
\[
S(A)=A^{-1}.
\]
Explicitly,
\[
S(a)=X,\qquad
S(b)=-Xbd^{-1},
\]
\[
S(c)=-d^{-1}cX,\qquad
S(d)=d^{-1}+d^{-1}cXbd^{-1}=h^{-1}a,
\]
where
\[
X=(a-bd^{-1}c)^{-1}=g^{-1}d.
\]
In other word, the antipode is given by
\begin{equation}\label{eqn2-3}
S(a)=d\,g^{-1},\qquad
S(b)=q^{-1}\,b\,h^{-1},\qquad
S(c)=-q^{-1}\,c\,g^{-1},\qquad
S(d)=a\,h^{-1}.
\end{equation}
or equivalently,
\begin{equation}\label{eqn2-4}
 S(a)=g^{-1}d,\qquad
S(b)=-q\,g^{-1}b,\qquad
S(c)=q\,h^{-1}c,\qquad
S(d)=h^{-1}a.
\end{equation}
Also
\[
\begin{aligned}
S(a^{-1})=(ad-q^{-1}bc)d^{-1}=gd^{-1},\qquad 
S(d^{-1})=(ad+qbc)a^{-1}=ha^{-1}.
\end{aligned}
\]
The last two can be written as
\[
S(a^{-1})=a-q^{-1}bc\,d^{-1},\qquad
S(d^{-1})=d+q\,bc\,a^{-1}.
\]

We define \(S\) anti-multiplicatively by setting
\[
S(xy)=S(y)S(x).
\]
The map \(S\) extends to \(H_q\) because \(S(a)=X\) is invertible and \(S(d)\) is invertible. Indeed,
\[
S(d)=d^{-1}(1+cXbd^{-1})=h^{-1}a,
\]
and \(cXbd^{-1}\) is nilpotent, in fact \((cXbd^{-1})^2=0\). Hence \(S(d)\) is invertible.

Now we  verify the antipode axioms. Since \(S(A)=A^{-1}\), we have
\[
\mu(\mathrm{id}\otimes S)\Delta(A)
=A A^{-1}=I_2
=\varepsilon(A)I_2,
\]
and
\[
\mu(S\otimes \mathrm{id})\Delta(A)
=A^{-1}A=I_2
=\varepsilon(A)I_2.
\]
Because the entries of \(A\) generate \(H_q\), these identities extend to all of \(H_q\). Thus \(S\) is the antipode.

 Therefore, the localization
\[
H_q=\e(A_q)[a^{-1},d^{-1}]
\]
is a Hopf algebra. Its Hopf structure is given by the matrix comultiplication \(\Delta(A)=A\otimes A\), the counit \(\varepsilon(A)=I_2\), and the antipode \(S(A)=A^{-1}\). 

We now prove that
\[
\mathcal B_H
=
\left\{
a^m b^\varepsilon c^\delta d^n
\;\middle|\;
m,n\in\mathbb Z,\ 
\varepsilon,\delta\in\{0,1\}
\right\}
\]
is a basis of $H_q$.

The spanning argument is the usual PBW reduction. One moves \(a\)-powers to the left and \(d\)-powers to the right using the relations
\[
ab=-q\,ba,\quad ac=-q\,ca,\quad db=q\,bd,\quad dc=q\,cd,
\]
and the remaining relation
\[
da-ad=(q-q^{-1})bc
\]
is used to interchange \(d\) and \(a\), producing \(bc\)-terms which are already in normal form. The negative powers are handled by the same relations, e.g.
\[
b a^{-1}=-q\,a^{-1}b,\qquad c a^{-1}=-q\,a^{-1}c,
\]
\[
d^{-1}b=q^{-1}b d^{-1},\qquad d^{-1}c=q^{-1}c d^{-1},
\]
and
\[
d a^{-1}=a^{-1}d-\lambda q^2\,a^{-2}bc,\qquad 
d^{-1}a=a d^{-1}-\lambda q^{-2}\,bc\,d^{-2},
\]
with \(\lambda=q-q^{-1}\). By the Diamond Lemma\cite{berg}, every element of \(H_q\) can be expressed as a finite linear combination of the above monomials, which are linearly independent and hence form a basis of \(H_q\).
Consequently, $H_q$ has a basis given by
\[
\left\{a^m b^\varepsilon c^\delta d^n\mid m,n\in\mathbb Z,\ \varepsilon,\delta\in\{0,1\}\right\}.
\]
 
 The proof is finished.
\end{pf}

\begin{cor}
The algebra
\[
H_q^1=\e(A_q)[g^{-1}]=\e(A_q)[h^{-1}]=H_q^2
\]
is a Hopf algebra with
\[
S(g)=h^{-1},
\qquad
S(g^{-1})=h.
\]
\end{cor}

\begin{pf}
By Theorem \ref{thm2-1}, it remains to determine the antipode of \(g\).

Set
\[
x=ad,\qquad y=bc.
\]
Then
\[
g=x-q^{-1}y,
\qquad
h=x+qy,
\qquad
y^2=0.
\]
Since \(a\) and \(d\) are invertible in \(H_q\), so is \(x=ad\). Moreover,
the defining relations imply
\[
xy=q^4yx,
\]
and hence
\[
yx^{-1}=q^4x^{-1}y.
\]
Therefore
\[
(x^{-1}y)^2
=
x^{-1}yx^{-1}y
=
q^4x^{-2}y^2
=
0.
\]

Writing
\[
g=x\left(1-q^{-1}x^{-1}y\right),
\]
we obtain
\[
\begin{aligned}
g^{-1}
=
\left(1-q^{-1}x^{-1}y\right)^{-1}x^{-1}
=
\left(1+q^{-1}x^{-1}y\right)x^{-1}
=
x^{-1}+q^{-1}x^{-1}yx^{-1}.
\end{aligned}
\]
Similarly,
\[
h^{-1}
=
x^{-1}-q\,x^{-1}yx^{-1}.
\]
Since \(y^2=0\), these formulas further give
\[
g^{-1}yh^{-1}
=
h^{-1}yg^{-1}
=
x^{-1}yx^{-1}.
\]

Using the anti-multiplicativity of \(S\), we have
\[
S(g)
=
S(ad-q^{-1}bc)
=
S(d)S(a)-q^{-1}S(c)S(b).
\]
Substituting the formulas in \eqref{eqn2-3} and \eqref{eqn2-4}, we obtain
\[
S(g)
=
ah^{-1}dg^{-1}
+
q^{-3}cg^{-1}bh^{-1}.
\]

For the first term, using \(ah^{-1}=h^{-1}a\) and
\(ad=g+q^{-1}y\), we have
\[
\begin{aligned}
ah^{-1}dg^{-1}
=
h^{-1}(ad)g^{-1}
=
h^{-1}(g+q^{-1}y)g^{-1}
=
h^{-1}
+
q^{-1}h^{-1}yg^{-1}
=
h^{-1}
+
q^{-1}x^{-1}yx^{-1}.
\end{aligned}
\]
For the second term, the relation
\[
cg^{-1}=-q^2g^{-1}c
\]
gives
\[
\begin{aligned}
q^{-3}cg^{-1}bh^{-1}
=
-q^{-1}g^{-1}cbh^{-1}
=
-q^{-1}g^{-1}yh^{-1}
=
-q^{-1}x^{-1}yx^{-1}.
\end{aligned}
\]
Consequently,
\[
S(g)
=
h^{-1}.
\]
Finally, since \(g\) is invertible and \(S\) is anti-multiplicative,
\[
S(g^{-1})
=
S(g)^{-1}
=
h.
\]

The proof is finished.
\end{pf}

\section{Group-like elements of $H_q$}\label{sec-3}
This section is devoted to  the group-like elements of the Hopf algebra \(H_q\). 
\subsection{The case where  $q$ is generic}

Put
\[
g=ad-q^{-1}bc,\qquad
h=ad+qbc,\qquad
u=ha^{-2}=(ad+qbc)a^{-2}.
\]
Then \(u\) is a group-like element of \(H_q\).

Indeed,
\[
\Delta(h)=h\otimes h+(1+q^2)\,bd\otimes cd
\]
and
\[
\Delta(a^{-2})
=
a^{-2}\otimes a^{-2}
-
(q^{-2}+q^{-4})\,ba^{-3}\otimes ca^{-3}.
\]
Hence
\[
\begin{aligned}
\Delta(ha^{-2})
=\Delta(h)\Delta(a^{-2})
=ha^{-2}\otimes ha^{-2}
 +(1+q^2)\,bd a^{-2}\otimes cd a^{-2}
 -(q^{-2}+q^{-4})\,hba^{-3}\otimes hca^{-3},
\end{aligned}
\]
where the remaining cross term vanishes since \(b^2=c^2=0\).

Using the defining relations, we have
\[
hba^{-3}=-q^2\,bd a^{-2},
\qquad
hca^{-3}=-q^2\,cd a^{-2}.
\]
Therefore
\[
\begin{aligned}
-(q^{-2}+q^{-4})\,hba^{-3}\otimes hca^{-3}
=-(q^{-2}+q^{-4})q^4\,
bd a^{-2}\otimes cd a^{-2}
=-(1+q^2)\,bd a^{-2}\otimes cd a^{-2}.
\end{aligned}
\]
The two extra terms cancel, and hence
\[
\Delta(u)=u\otimes u.
\]
Moreover,
\[
\varepsilon(u)=\varepsilon(h)\varepsilon(a)^{-2}=1.
\]
Thus \(u\) is group-like in \(H_q\).

Assume that  \(q\) is not a root of unity,  we now determine group-like elements in the Hopf algebra $H_q$. 

Define the quantum
Berezinian by
\[
D=(a-bd^{-1}c)d^{-1}
=ad^{-1}-bd^{-1}cd^{-1}
=gd^{-2}.
\]
Since
\[
hg
=(ad+qbc)(ad-q^{-1}bc)
=a^2d^2,
\]
we obtain
\[
D=gd^{-2}=h^{-1}a^2=u^{-1}.
\]

\begin{prop}
Assume that \(q\) is not a root of unity. Then the set of group-like elements in  $H_q$ is
\[
\operatorname{G}(H_q)
=
\left\{u^k\mid u=ha^{-2},k\in\mathbb Z\right\}
=
\left\{D^n\mid n\in\mathbb Z\right\}
\cong\mathbb Z.
\]
\end{prop}

\begin{pf}
Since \(D=u^{-1}\), we have
\[
\Delta(D)=D\otimes D,
\qquad
\varepsilon(D)=1.
\]
Thus \(D\) is a group-like element of \(H_q\). Its inverse is \(D^{-1}\), and every power \(D^n\), \(n\in\mathbb Z\), is again group-like.

Conversely, if \(x\in H_q\) satisfies
\[
\Delta(x)=x\otimes x,\qquad \varepsilon(x)=1,
\]
Modulo the ideal \(I=(b,c)\), we have \(b=c=0\), so
\[
H_q/I\cong K[a^{\pm1},d^{\pm1}],
\]
with
\[
\Delta(a)=a\otimes a,\qquad \Delta(d)=d\otimes d.
\]
Thus any group-like element \(x\in H_q\) has image
\[
x\equiv a^m d^l \pmod I,\qquad m,l\in\mathbb Z.
\]
For \(k\in\mathbb Z\), one computes
\[
\Delta(a^k)=a^k\otimes a^k+
\frac{q^{2k}-1}{q^2-1}\,b a^{k-1}\otimes c a^{k-1},
\]
and similarly for \(d^k\). Comparing the \(I\)-components in
\[
\Delta(x)=x\otimes x
\]
gives the condition
\[
q^{2(m+l)}=1.
\]
Since \(q\) is not a root of unity, \(q^2\) is also not a root of unity, so this forces
\[
m+l=0.
\]
Hence every group-like element must reduce modulo \(I\) to
\[
a^m d^{-m}.
\]
Now
\[
u=ha^{-2}=(ad+qbc)a^{-2}
\]
is group-like, because
\[
\Delta(u)=u\otimes u.
\]
Modulo \(I\),
\[
u\equiv d a^{-1}=a^{-1}d \mod I.
\]
Therefore
\[
u^{-m}\equiv a^m d^{-m} \mod I.
\]
By uniqueness of group-like lifts modulo \(I\), every group-like element is of the form \(u^{-m}\), i.e. a power of \(u\).
Thus
\[
\operatorname{G}(H_q)=\{\,u^k\mid k\in\mathbb Z\,\}
\cong \mathbb Z,
\qquad
u=ha^{-2}.
\]
Equivalently, since
\[
u^{-1}=gd^{-2}=D,
\] we also have
\[
\operatorname{G}(H)=\{\,D^n\mid n\in\mathbb Z\}.
\]
In other word, the group of group-like elements of \(H_q\) is infinite cyclic, generated by the quantum Berezinian \(D\).

This completes the proof.
\end{pf}

\subsection{The case where $q$ is a primitive $n$-th root of unity}

We begin by establishing several formulas under the condition  that $q$ is a primitive
$n$-th root of unity with $n \geq 2$,  which will be used later.

\begin{lem}\label{lem3-2}
For \(k\geq 1\),
\[
\Delta(a^k)
=
\begin{cases}
a^k\otimes a^k
+
\dfrac{q^{2k}-1}{q^2-1}\,
ba^{k-1}\otimes ca^{k-1},
& q^2\ne 1,\\[8pt]
a^k\otimes a^k
+
kba^{k-1}\otimes ca^{k-1},
& q^2=1,
\end{cases}
\]
and
\[
\Delta(d^k)
=
\begin{cases}
d^k\otimes d^k
+
\dfrac{q^{2k}-1}{q^2-1}\,
cd^{k-1}\otimes bd^{k-1},
& q^2\ne 1,\\[8pt]
d^k\otimes d^k
+
kcd^{k-1}\otimes bd^{k-1},
& q^2=1.
\end{cases}
\]
\end{lem}

\begin{pf}
Set
\[
x=a\otimes a,\qquad y=b\otimes c.
\]
Then
\[
\Delta(a)=x+y.
\]
Since \(b^2=c^2=0\), we have \(y^2=0\), and hence
\[
(x+y)^k
=
x^k+\sum_{i=0}^{k-1}x^iyx^{k-1-i}.
\]
The relations
\[
ab=-qba,\qquad ac=-qca
\]
imply
\[
a^iba^{k-1-i}=(-q)^i ba^{k-1},
\qquad
a^ica^{k-1-i}=(-q)^i ca^{k-1}.
\]
Therefore
\[
x^iyx^{k-1-i}
=
q^{2i}\,ba^{k-1}\otimes ca^{k-1},
\]
and consequently
\[
\Delta(a^k)
=
a^k\otimes a^k
+
\left(\sum_{i=0}^{k-1}q^{2i}\right)
ba^{k-1}\otimes ca^{k-1}.
\]
This gives the stated formula for \(\Delta(a^k)\).

The formula for \(\Delta(d^k)\) follows similarly from
\[
\Delta(d)=c\otimes b+d\otimes d
\]
and the relations
\[
dc=qcd,\qquad db=qbd.
\]
This proves the lemma.
\end{pf}


\begin{lem}
For \(k\geq1\),
\[
\Delta(g^k)
=
\begin{cases}
g^k\otimes g^k
+
\dfrac{1-q^{-4k}}{1-q^{-2}}\,
\left(g^{k-1}ac\right)\otimes
\left(g^{k-1}ab\right),
& q^2\ne1,\\[8pt]
g^k\otimes g^k
+
2k\left(g^{k-1}ac\right)\otimes
\left(g^{k-1}ab\right),
& q^2=1,
\end{cases}
\]
and
\[
\Delta(h^k)
=
\begin{cases}
h^k\otimes h^k
+
\dfrac{1-q^{-4k}}{1-q^{-2}}\,
\left(h^{k-1}db\right)\otimes
\left(h^{k-1}dc\right),
& q^2\ne1,\\[8pt]
h^k\otimes h^k
+
2k\left(h^{k-1}db\right)\otimes
\left(h^{k-1}dc\right),
& q^2=1.
\end{cases}
\]
\end{lem}

\begin{pf}
A direct computation gives
\[
\Delta(g)
=
g\otimes g+(1+q^{-2})\,ac\otimes ab.
\]
The relations
\[
g(ac)=-q^2(ac)g,\qquad
g(ab)=-q^2(ab)g
\]
imply
\[
(ac)g=-q^{-2}g(ac),\qquad
(ab)g=-q^{-2}g(ab).
\]
Since
\[
(ac\otimes ab)^2=0,
\]
we obtain
\[
\begin{aligned}
\Delta(g^k)
&=
g^k\otimes g^k
+(1+q^{-2})
\sum_{i=0}^{k-1}
g^i(ac)g^{k-1-i}
\otimes
g^i(ab)g^{k-1-i}.
\end{aligned}
\]
Using the above commutation relations gives
\[
\Delta(g^k)
=
g^k\otimes g^k
+
\left(\sum_{r=0}^{2k-1}q^{-2r}\right)
\left(g^{k-1}ac\right)\otimes
\left(g^{k-1}ab\right).
\]
The result follows from
\[
\sum_{r=0}^{2k-1}q^{-2r}
=
\begin{cases}
\dfrac{1-q^{-4k}}{1-q^{-2}}, & q^2\ne1,\\[8pt]
2k, & q^2=1.
\end{cases}
\]

Similarly, we obtain
\[
\Delta(h^k)
=
h^k\otimes h^k
+
\left(q+q^{-1}\right)
\left(\sum_{j=0}^{k-1}q^{-4j}\right)
\left(h^{k-1}bd\right)\otimes
\left(h^{k-1}dc\right).
\]
Equivalently,
\[
\Delta(h^k)
=
\begin{cases}
h^k\otimes h^k
+
\dfrac{1-q^{-4k}}{1-q^{-2}}\,
\left(h^{k-1}db\right)\otimes
\left(h^{k-1}dc\right),
& q^2\ne1,\\[8pt]
h^k\otimes h^k
+
2k\left(h^{k-1}db\right)\otimes
\left(h^{k-1}dc\right),
& q^2=1.
\end{cases}
\]
\end{pf}

\begin{lem}
For \(k\geq1\),
\[
g^k
=
\begin{cases}
a^kd^k
-
q^{-(2k-1)}
\dfrac{1-q^{-2k}}{1-q^{-2}}\,
a^{k-1}d^{k-1}bc,
& q^2\ne1,\\[10pt]
a^kd^k
-
kq\,a^{k-1}d^{k-1}bc,
& q^2=1.
\end{cases}
\]
\end{lem}

\begin{pf}
Set
\[
y=bc,\qquad \alpha=q-q^{-1}.
\]
The defining relations give
\[
ay=q^2ya,\qquad dy=q^2yd,
\]
and hence
\begin{equation}\label{eqn4-1}
ya=q^{-2}ay,\qquad yd=q^{-2}dy.
\end{equation}
In particular,
\[
yad=q^{-4}ady.
\]

For \(k\geq1\),
\begin{equation}\label{eqn4-2}
d^ka
=
ad^k
+
\alpha[k]_{q^{-2}}d^{k-1}y,
\end{equation}
where
\[
[k]_{q^{-2}}
=
1+q^{-2}+\cdots+q^{-2(k-1)}.
\]
This follows by induction from
\[
da=ad+\alpha y
\]
and \(yd=q^{-2}dy\).

For \(k=1\), the assertion follows immediately from
\[
g=ad-q^{-1}bc.
\]

Suppose inductively that
\[
g^k
=
a^kd^k
-
C_k a^{k-1}d^{k-1}y,
\]
where
\[
C_k=q^{-(2k-1)}[k]_{q^{-2}}.
\]
Then
\[
g^{k+1}
=
\left(a^kd^k-C_ka^{k-1}d^{k-1}y\right)
(ad-q^{-1}y).
\]
Since \(y^2=0\),
\[
g^{k+1}
=
a^kd^kad
-
q^{-1}a^kd^ky
-
C_ka^{k-1}d^{k-1}yad.
\]
By \eqref{eqn4-2},
\[
\begin{aligned}
a^kd^kad
=
a^k(d^ka)d
=
a^{k+1}d^{k+1}
+
\alpha[k]_{q^{-2}}q^{-2}a^kd^ky.
\end{aligned}
\]
Moreover, by \eqref{eqn4-1},
\[
a^{k-1}d^{k-1}yad
=
q^{-4}a^kd^ky,
\]
since the remaining terms contain \(y^2\) and hence vanish.
Therefore
\[
\begin{aligned}
g^{k+1}
&=
a^{k+1}d^{k+1}
+
\left(
\alpha[k]_{q^{-2}}q^{-2}
-q^{-1}
-C_kq^{-4}
\right)a^kd^ky.
\end{aligned}
\]
Using
\[
C_{k+1}
=
q^{-1}
+
C_kq^{-4}
-
\alpha[k]_{q^{-2}}q^{-2},
\]
which follows from
\[
[k+1]_{q^{-2}}
=
1+q^{-2}[k]_{q^{-2}},
\]
we obtain
\[
g^{k+1}
=
a^{k+1}d^{k+1}
-
C_{k+1}a^kd^ky.
\]
This completes the induction.

Similarly,
\[
h^k
=
a^kd^k
+
q[k]_{q^{-2}}\,
a^{k-1}d^{k-1}bc,
\]
when \(q^2\ne1\), while
\[
[k]_{q^{-2}}=k
\]
when \(q^2=1\).

The proof is finished.
\end{pf}

 Recall that
\[
g=ad-q^{-1}bc,\qquad
h=ad+qbc,\qquad
u=ha^{-2}.
\]
For \(n>2\), set
\[
N=
\begin{cases}
n, & n\ \text{odd},\\[4pt]
\dfrac{n}{2}, & n\ \text{even}.
\end{cases}
\]

\begin{prop}
Assume that \(q\) is a primitive \(n\)-th root of unity. Then the group of group-like elements of $H_q$ is
\[
\operatorname{G}(H_q)=
\begin{cases}
\left\{\,u^k\mid k\in\mathbb Z\,\right\}\cong \mathbb Z,
& n=2,\\[4mm]
\left\{\,u^k a^{Nm}\mid k,m\in\mathbb Z\,\right\}\cong \mathbb Z^2,
& n>2.
\end{cases}
\]
\end{prop}

\begin{pf}
Let \(I=(b,c)\). Then \(I\) is a Hopf ideal of \(H_q\). In the quotient
\(H_q/I\), we have \(b=c=0\), so \(a\) and \(d\) commute and
\[
H_q/I\cong K[a^{\pm1},d^{\pm1}].
\]
The coproduct becomes
\[
\Delta(a)=a\otimes a,\qquad
\Delta(d)=d\otimes d.
\]
Hence the image of any group-like element \(x\in H_q\) is a monomial
\[
x\equiv a^m d^l \pmod I,\qquad m,l\in\mathbb Z.
\]
Now compute the coproduct of \(a^m d^l\).
For any integer $k$, define
\[
F(k)=
\begin{cases}
\dfrac{q^{2k}-1}{q^2-1}, & q^2\ne1,\\[6pt]
k, & q^2=1.
\end{cases}
\]
Then by Lemma \ref{lem3-2}
\[
\Delta(a^k)=a^k\otimes a^k+F(k)\,b a^{k-1}\otimes c a^{k-1},
\]
and
\[
\Delta(d^k)=d^k\otimes d^k+F(k)\,c d^{k-1}\otimes b d^{k-1}.
\]
Using these formulas, the obstruction for \(a^m d^l\) to lift to a group-like element is
\[
F(m)+q^{2m}F(l)=0.
\]
This is equivalent to
\[
q^{2(m+l)}=1
\]
if\(q^2\neq 1\). 
Thus \(m+l\) must be a multiple of the order of \(q^2\), i.e.
\[
m+l\in N\mathbb Z,
\quad\text{ where } \
N=
\begin{cases}
n,& n\ \text{odd},\\[4mm]
n/2,& n\ \text{even},\ n>2.
\end{cases}
\]
If \(n=2\), then \(q^2=1\), and the above condition reduces to
\[
m+l=0.
\]
Therefore, for \(n>2\), the possible pairs \((m,l)\) form the lattice
generated by
\[
(-1,1)\quad\text{and}\quad(N,0).
\]
The pair \((-1,1)\) corresponds to
\[
u=ha^{-2}=a^{-1}d+q^{-1}bc\,a^{-2},
\]
which is group-like. The pair \((N,0)\) corresponds to \(a^N\), which is also a group-like, since \(F(N)=0\). Hence all
group-like elements are of the form
\[
u^k a^{Nm},\qquad k,m\in\mathbb Z.
\]
Since \(ha=ah\), the elements \(u\) and \(a^N\) commute. Furthermore,
modulo \(I\),
\[
u^k a^{Nm}\equiv d^k a^{-k+Nm},
\]
and these are distinct monomials for distinct pairs \((k,m)\).
Therefore
\[
\operatorname{G}(H_q)
=
\left\{\,u^k a^{Nm}\mid k,m\in\mathbb Z\,\right\}
\cong\mathbb Z^2.
\]

For \(n=2\), the condition is \(m+l=0\), so only powers of \(u=ha^{-2}\) occur. Hence
\[
\operatorname{G}(H_q)
=
\{u^k\mid k\in\mathbb Z\}.
\]
 Therefore
\[
\operatorname{G}(H_q)\cong\mathbb Z.
\]

This proves the proposition.
\end{pf}


\begin{rk}
For \(n>2\), one also has
\[
\operatorname{G}(H_q)=\left\{\,u^k d^{Nm}\mid k,m\in\mathbb Z\,\right\},
\]
since \(d^N\) is group-like and differs from \(a^N\) by a power of \(u\).

Note that
\(gd^{-2}\in\operatorname{G}(H_q)\).
 In fact, since
\[
u=ha^{-2},\qquad hg=a^2d^2,\qquad ha=ah,
\]
we obtain
\[
gd^{-2}=h^{-1}a^2=a^2h^{-1}=u^{-1}.
\]
\end{rk}



\section{The quotients of $H_q$}\label{sec-4}

 In this section, we  study several natural quotients obtained by imposing finite-order relations on the quantum Berezinian and on powers of $a$ and $d$.

\subsection{The quotients $\h$ associated with the quantum Berezinian}

We have shown that, for any invertible $q$, the element
\[
u=ha^{-2},\qquad h=ad+qbc,
\]
is group-like in
\[
H_q=\e(A_q)[a^{-1},d^{-1}].
\]
We refer to $u$, or equivalently to $D=u^{-1}$, as the quantum Berezinian.

Let
\[
\h=H_q/(u^n-1).
\]
Since $u$ is group-like, $(u^n-1)$ is a Hopf ideal of $H_q$, and hence the Hopf structure of $H_q$ descends to $\h$. Recall that
\[
ua=au,\qquad ub=-bu,\qquad uc=-cu.
\]
If $n$ is odd and $\operatorname{char}\kf\ne2$, then $u^n=1$ and $ub=-bu$ imply
\[
b=u^n b=(-1)^n b u^n=-b,
\]
so $b=0$ in $\h$. Similarly, $c=0$. Consequently,
\[
da=ad,\qquad h=ad+qbc=ad,
\]
and hence
\[
u=ha^{-2}=ad\,a^{-2}=da^{-1}.
\]
The relation $u^n=1$  implies
\[
d^n=a^n.
\]
Thus $\h$ is generated by the commuting invertible elements $a$ and $u$, subject to
\[
u^n=1,\qquad d=ua.
\]
The Hopf structure of $H_q$ descends to the quotient
\[
\Delta(a)=a\otimes a,\qquad \Delta(d)=d\otimes d,
\]
which deduce that
\[
\Delta(u)=\Delta(d)\Delta(a^{-1})
=(d\otimes d)(a^{-1}\otimes a^{-1})
=d a^{-1}\otimes d a^{-1}
=u\otimes u.
\]
The counit is
\[
\varepsilon(a)=\varepsilon(d)=\varepsilon(u)=1,
\]
and the antipode is
\[
S(a)=a^{-1},\qquad S(d)=d^{-1},\qquad S(u)=u^{-1}.
\] Therefore, if $n$ is odd and $\operatorname{char}\kf\ne2$, then $\h$ is the group algebra $\kf[\mathbb Z\times\mathbb Z_n]$, with basis
\[
\left\{\,a^m u^k=a^{m-k}d^k
\;\middle|\;
m\in\mathbb Z,\ k=0,1,\dots,n-1
\,\right\}.
\]

We next consider the case in which $n$ is even.

\begin{thm}
Assume that $q$ is generic and that $n\ge2$ is even. Then
\[
\h=H_q/(u^n-1)
\]
is a Hopf algebra with basis
\[
\left\{\,a^m u^k b^\varepsilon c^\delta
\;\middle|\;
m\in\mathbb Z,\ k\in\mathbb Z/n\mathbb Z,\ \varepsilon,\delta\in\{0,1\}
\,\right\}.
\]
\end{thm}

\begin{pf}
Let
\[
H_q=\e(A_q)[a^{-1},d^{-1}],\qquad u=ha^{-2},\qquad h=ad+qbc,
\]
and consider the ideal
\[
I=(u^n-1)\subseteq H_q.
\]
Since $u$ is group-like,
\[
\Delta(u^n)=u^n\otm u^n,
\]
and hence
\[
\Delta(u^n-1)
=(u^n-1)\otimes u^n+1\otimes(u^n-1).
\]
Moreover,
\[
\varepsilon(u^n-1)=0
\]
and
\[
S(u^n-1)=u^{-n}-1=-u^{-n}(u^n-1)\in I.
\]
Thus $I$ is a Hopf ideal, and the quotient
\[
\h=H_q/(u^n-1)
\]
inherits the Hopf structure of $H_q$.

In $\h$, we have
\[
u^n=1,\qquad ua=au,\qquad ub=-bu,\qquad uc=-cu,
\]
together with
\[
ab=-qba,\qquad ac=-qca,\qquad b^2=c^2=0,\qquad bc=cb.
\]
Moreover, $d$ is not an independent generator, since
\[
d=ua-q\,a^{-1}bc.
\]
Thus $\h$ is generated by
\[
a^{\pm1},\ u,\ b,\ c
\]
with the above relations and $u^n=1$. The subalgebra generated by $b$ and $c$ is
\[
\kf[b,c]/(b^2,c^2),\qquad bc=cb.
\]
Since $a$ and $u$ commute and act on \(b,c\) via
\[
a:b\mapsto -q b,\quad c\mapsto -q c,\qquad
u:b\mapsto -b,\quad c\mapsto -c,
\]
one PBW basis is given by ordered monomials. Thus for even $n$, a basis of \(\h\) is
\[
\left\{\,a^m u^k b^\varepsilon c^\delta
\;\middle|\;
m\in\mathbb Z,\ k=0,1,\dots,n-1,\ \varepsilon,\delta\in\{0,1\}
\,\right\}
\]
This proves the theorem.
\end{pf}

\subsection{The quotients $\m$ when $q$ is a primitive $n$-th root of unity with $n>2$}

Assume that $q$ is a primitive $n$-th root of unity with $n>2$, and set
\[
N=\operatorname{lcm}(2,n)
=
\begin{cases}
2n,& n\ \text{odd},\\
n,& n\ \text{even}.
\end{cases}
\]
We define
\[
\m=H_q\big/\lr{a^N-1,d^N-1}.
\]
By Lemma~\ref{lem3-2},
\[
\Delta(a^N)=a^N\otm a^N,\qquad
\Delta(d^N)=d^N\otm d^N.
\]
Hence
\[
\Delta(a^N-1)
=(a^N-1)\otm a^N+1\otm(a^N-1),
\]
and
\[
\Delta(d^N-1)
=(d^N-1)\otm d^N+1\otm(d^N-1).
\]
Since $a^N$ and $d^N$ are group-like,
\[
S(a^N-1)=a^{-N}-1=-a^{-N}(a^N-1),
\]
and similarly
\[
S(d^N-1)=d^{-N}-1=-d^{-N}(d^N-1).
\]
Therefore
\[
I=\lr{a^N-1,d^N-1}
\]
is a Hopf ideal of $H_q$.

\begin{thm}
Assume that $q$ is a primitive $n$-th root of unity, where $n>2$. Then $\m$ is a finite-dimensional Hopf algebra with basis
\[
{\mathcal B}=
\left\{a^i b^\epsilon c^\delta d^j
\;\middle|\;
\epsilon,\delta\in\{0,1\},\ i,j\in\mathbb Z_N
\right\}.
\]
In particular,$
\dim\m=4N^2.$
\end{thm}

\begin{pf}
It remains to prove that
\[
{\mathcal B}=
\left\{a^i b^\epsilon c^\delta d^j
\;\middle|\;
\epsilon,\delta\in\{0,1\},\ i,j\in\mathbb Z_N
\right\}
\]
is a basis of $\m$. We use the Diamond Lemma for associative algebras.

Use the degree-lexicographic order induced by
\[
a<b<c<d.
\]
The defining relations of $H_q$ give the rewrite rules
\[
\begin{aligned}
&ba\to -q^{-1}ab,\quad
ca\to -q^{-1}ac,\quad
cb\to bc,\quad
db\to qbd,\\
&dc\to qcd,\quad
da\to ad+(q-q^{-1})bc,
b^2\to0,\quad c^2\to0.
\end{aligned}
\]
In the quotient we also have
\[
a^N\to1,\qquad d^N\to1.
\]
Every word therefore reduces to a linear combination of monomials of the form
\[
a^i b^\epsilon c^\delta d^j,
\qquad 0\le i,j<N,\quad \epsilon,\delta\in\{0,1\}.
\]
Thus $\mathcal B$ spans $\m$.

%
%
Now we prove the linear independence of
$\mathcal B$. Construct a $4N^2$-dimensional vector space $V$ with basis
\[
\{\,v_{i,\epsilon,\delta,j}
\mid i,j\in\mathbb Z_N,\ \epsilon,\delta\in\{0,1\}\,\}.
\]
Define linear operators $A,B,C,D$ on $V$ by
\[
A v_{i,\epsilon,\delta,j}=v_{i+1,\epsilon,\delta,j},
\]
\[
B v_{i,0,\delta,j}=(-q^{-1})^i v_{i,1,\delta,j},\qquad
B v_{i,1,\delta,j}=0,
\]
\[
C v_{i,\epsilon,0,j}=(-q^{-1})^i v_{i,\epsilon,1,j},\qquad
C v_{i,\epsilon,1,j}=0,
\]
and
\[
D v_{i,\epsilon,\delta,j}=
\begin{cases}
v_{i,0,0,j+1}+(q-q^{-1})[i]_{q^{-2}}v_{i-1,1,1,j},
& \epsilon=\delta=0,\\[2mm]
q^{\epsilon+\delta}v_{i,\epsilon,\delta,j+1},
& \text{otherwise},
\end{cases}
\]
where all indices are taken modulo $N$. These formulas are well defined because $(-q^{-1})^N=1$ and $[i+N]_{q^{-2}}=[i]_{q^{-2}}$.

A direct verification gives
\[
AB=-qBA,\quad AC=-qCA,\quad DB=qBD,\quad DC=qCD,
\]
\[
BC=CB,\quad B^2=C^2=0,\quad DA-AD=(q-q^{-1})BC.
\]
Moreover,
\[
A^N=D^N=1,
\]
where the equality $D^N=1$ follows from $q^N=1$ and $[N]_{q^2}=0$. Hence Thus this representation factors through the quotient $\m$.

Applying the monomial $a^i b^\epsilon c^\delta d^j$ to $v_{0,0,0,0}$ gives
\[
D^jv_{0,0,0,0}=v_{0,0,0,j},
\]
since the additional term in $D$ vanishes when $i=0$.  Then
\[
C^\delta v_{0,0,0,j}=
\begin{cases}
v_{0,0,1,j}, & \delta=1,\\
v_{0,0,0,j}, & \delta=0,
\end{cases}
\]
and similarly for \(B^\epsilon\). Finally, \(A^i\) shifts the first index by \(i\). Hence
\[
a^i b^\epsilon c^\delta d^j\,v_{0,0,0,0}
=
\lambda_{i,\epsilon,\delta,j}\,v_{i,\epsilon,\delta,j}
\]
with \(\lambda_{i,\epsilon,\delta,j}\neq 0\).

The vectors \(v_{i,\epsilon,\delta,j}\) are distinct basis vectors of \(V\). Therefore, if
\[
\sum_{i,j,\epsilon,\delta} \alpha_{i,\epsilon,\delta,j}\,a^i b^\epsilon c^\delta d^j=0
\]
in \(h_q\), then applying both sides to \(v_{0,0,0,0}\) gives
\[
\sum \alpha_{i,\epsilon,\delta,j}\lambda_{i,\epsilon,\delta,j}\,v_{i,\epsilon,\delta,j}=0.
\]
Since the \(v_{i,\epsilon,\delta,j}\) are linearly independent and \(\lambda_{i,\epsilon,\delta,j}\neq0\), all \(\alpha_{i,\epsilon,\delta,j}=0\). Thus \(\mathcal B\) is linearly independent.
Therefore
\[
{\mathcal B}=
\left\{\,a^i b^\epsilon c^\delta d^j\mid \epsilon,\delta\in\{0,1\},\ i,j\in\mathbb Z_N\,\right\}
\]
is a basis of \(\m\).
\end{pf}

\subsection{The quotients $\m$  when the case $q=-1$ }

The exceptional case $n=2$, equivalently $q=-1$, is different.
 The ideal
\[
I=(a^2-1,d^2-1)
\]
is not a Hopf ideal, and hence the quotient does not inherit the coproduct of $H_q$.

Indeed, using $ba=-q^{-1}ab$ and $ca=-q^{-1}ac$, we obtain
\[
\begin{aligned}
\Delta(a^2-1)
&=\Delta(a)^2-1\otimes1
=a^2\otimes a^2+ab\otimes ac+ba\otimes ca-1\otimes1\\
&=(a^2-1)\otimes a^2+1\otimes(a^2-1)
 +(1+q^{-2})ab\otimes ac.
\end{aligned}
\]
The first two terms lie in \(I\otimes H_q+H_q\otimes I\), but the last term does not vanish,
since the extra term of the quotient
  \[
  (1+q^{-2})ab\otimes ac
  \]
  is \(2ab\otimes ac\), which is not in \(I\otimes H_q+H_q\otimes I\) in general. 

Thus $I$ is not a Hopf ideal, so the induced coproduct does not descend to the quotient. Hence \(\h\) is not a Hopf algebra with the inherited Hopf structure.

We next compare the quotients defined by $g^2-1$ and $h^2-1$. The algebra automorphism
\[
\varphi:H_q\to H_q,
\qquad
a\mapsto a,\quad d\mapsto-d,\quad b\mapsto b,\quad c\mapsto c
\]
preserves the defining relations. Since, for $q=-1$,
\[
g=ad+bc,
\qquad
h=ad-bc,
\]
we have
\[
\varphi(g)=-ad+bc=-h.
\]
Hence
\[
\varphi(g^2-1)=h^2-1,
\]
and $\varphi$ induces an algebra isomorphism
\[
H_q/(g^2-1)\cong H_q/(h^2-1).
\]

Since \(g^2=1\) and \((bc)^2=0\),
\[
ad=g-bc
\]
is invertible, with inverse \(g+bc\). Hence \(a\) and \(d\) become units in \(H_q/(g^2-1)\). Thus, 
\[
\left\{\,a^m g^\varepsilon b^\delta c^\gamma \mid m\in\mathbb Z,\ \varepsilon,\delta,\gamma\in\{0,1\}\,\right\}\] Similarly,
\[
\left\{\,a^m h^\varepsilon b^\delta c^\gamma
\;\middle|\;
m\in\mathbb Z,\ \varepsilon,\delta,\gamma\in\{0,1\}\,\right\}
\]
forms a basis of $H_q/(h^2-1)$.

These quotients are not Hopf algebras with the inherited coproduct. 
Indeed,
\[
\Delta(g)=g\otimes g+2\,ac\otimes ab,
\]
and
\[
\Delta(g^2-1)=g^2\otm g^2-1\otimes 1
+4\,gac\otimes gab
=\cb{g^2-1}\otm 1+g^2\otm\cb{g^2-1}+4\,gac\otimes gab,
\] 
which is not in \((g^2-1)\otimes H_q+H_q\otimes(g^2-1)\). 

Hence \((g^2-1)\) is not a Hopf ideal and $H_q/(g^2-1)$
is not a Hopf algebra with the inherited coproduct. The same conclusion holds for $H_q/(h^2-1)$.



\section{Structure of $\m$}

In this section, we study the algebraic structure and we show that $\m$
decomposes into a direct sum of special biserial
algebras and hence is of tame representation type.

The relations
\[
a^N=d^N=1,\qquad b^2=c^2=0,\qquad bc=cb,
\]
together with the $q$-commutation rules, force
every monomial to be expressible in the form
\[
a^i d^j b^\varepsilon c^\delta,
\qquad i,j\in\mathbb Z/N\mathbb Z,\qquad
\varepsilon,\delta\in\{0,1\}.
\]
Hence
\[
\dim\m=4N^2.
\]
We claim that
the Ext-quiver of $\m$ decomposes into $N$
disjoint cycles of length $N$, and each cycle
with relations gives a special biserial algebra.

To see this fact,
modulo the radical generated by $b$ and $c$,
the algebra becomes
\[
\m/\operatorname{rad}\m
\cong
\kf[a,d]/(a^N-1,\;d^N-1,\;da-ad)
\cong
\kf[\mathbb Z_N\times\mathbb Z_N].
\]
Thus,  the simple
$\m$-modules are one-dimensional
\[
S_{\alpha,\beta}=\kf v,\qquad
av=\alpha v,\quad dv=\beta v,\quad bv=cv=0,
\]
where
\[
\alpha^N=1,\qquad \beta^N=1.
\]
So there are $N^2$ simple modules, labelled by
$(\alpha,\beta)\in\mu_N\times\mu_N$, where
$\mu_N$ is the group of $N$-th roots of unity.

From the relations
\[
ab=-qba,\quad db=qbd,\quad
ac=-qca,\quad dc=qcd,
\]
we see that both $b$ and $c$ shift
weights according to
\[
(\alpha,\beta)\longmapsto
(-q\alpha,q\beta).
\]
Therefore the Ext-quiver has
\begin{itemize}
\item[-] vertices
$(\alpha,\beta)\in\mu_N\times\mu_N$;

\item[-] two arrows $b,c$ from
$(\alpha,\beta)$ to $(-q\alpha,q\beta)$;

\item[-] relations induced by
$b^2=c^2=0$ and $bc=cb$.
\end{itemize}

The map
\[
T(\alpha,\beta)=(-q\alpha,q\beta)
\]
has order $N$. Hence the quiver splits
into $N$ disjoint cycles of length $N$.
Consequently,
\[
\m\cong A^{\oplus N},
\]
where $A$ is the algebra of one cycle of length
$N$ with two arrows per vertex and the
relations described below.

The algebra $A$ of one cycle of length $N$
is a finite-dimensional algebra with basis
\[
\left\{e_i,\; B_i,\; C_i,\; D_i
\mid i\in\mathbb Z/N\mathbb Z\right\},
\]
where the multiplication is determined by
\begin{itemize}
\item[-] $e_i$ are orthogonal idempotents:
\[
e_i e_j=\delta_{ij}e_i,\qquad
\sum_{i\in\mathbb Z_N}e_i=1.
\]

\item[-]
\(
e_{i+1}B_i=B_i e_i=B_i,\qquad
e_{i+1}C_i=C_i e_i=C_i.
\)

\item[-]
\(
D_i=B_{i+1}C_i=C_{i+1}B_i,\qquad
e_{i+2}D_i=D_i e_i=D_i.
\)

\item[-]
\(
B_{i+1}B_i=0,\qquad
C_{i+1}C_i=0,\qquad
B_{i+1}C_i=C_{i+1}B_i.
\)
\end{itemize}

Equivalently, $A$ is the path algebra of the cyclic
quiver with $N$ vertices and two arrows
$B_i,C_i:i\to i+1$, modulo the ideal $I$
generated by
\[
B_{i+1}B_i,\quad
C_{i+1}C_i,\quad
B_{i+1}C_i-C_{i+1}B_i,
\]
where
\[
Q:\ \xymatrix{
0\ar@<.5ex>[r]^{B_0}\ar@<-.5ex>[r]_{C_0}
&1\ar@<.5ex>[r]^{B_1}\ar@<-.5ex>[r]_{C_1}
&\cdots\ar@<.5ex>[r]^{B_{N-1}}
\ar@<-.5ex>[r]_{C_{N-1}}&0
}
\]
with indices taken modulo $N$.
All paths of length at least three are zero,
and the remaining products are determined
by the above relations and the path-algebra rules.

The relation
\[
da-ad=(q-q^{-1})bc
\]
involves $a,d$ and the nilpotent element $bc$.
In the basic algebra, $a$ and $d$ are not
presented as generators, they are replaced
by their actions on the simple modules.
Multiplying the relation by $b$ or $c$
gives zero on both sides. Indeed,
\[
(da-ad)b
=(q-q^{-1})bcb
=(q-q^{-1})b^2c=0,
\]
and similarly for $c$.
Thus this relation does not introduce any new relation among the arrows \(b,c\) in the basic algebra.

Thus, the basic algebra is exactly the path algebra of the quiver with relations \(b^2=c^2=0,\;bc=cb\).

 \subsection*{Acknowledgment.}
The works is partially supported by the National Natural Science Foundation of China (No. 12471038, 12561007).

\subsection*{Declaration on the Use of Generative AI.} 
The authors used Deepseek to improve the language and presentation of the manuscript and as an additional tool to verify the logical consistency of some proofs. All mathematical arguments, statements, and references were independently verified by the authors, who take full responsibility for the content of the paper.

\subsection*{Ethical Approval} Not applicable.

\subsection*{Conflict of interest} The authors declare that they have no conflict of interest.

\end{document}